\documentclass[11pt,a4paper]{article}
\usepackage[margin=.8in]{geometry}
\usepackage{graphicx}
\usepackage{verbatim}
\usepackage{algorithmic}
\usepackage{algorithm}
\usepackage{enumerate}
\usepackage{framed}
\usepackage{marginnote}
\usepackage{color}
\usepackage{hyperref}
\hypersetup{
    colorlinks=true,    linkcolor=blue,    filecolor=magenta,         urlcolor=cyan}

\usepackage{amsmath,amssymb,amsthm,mathtools,booktabs,array,microtype}

\allowdisplaybreaks

\newtheorem{theorem}{Theorem}

\newtheorem{lemma}[theorem]{Lemma}

\newtheorem{proposition}[theorem]{Proposition}
\newtheorem{definition}[theorem]{Definition}
\newtheorem{observation}{Observation}

\newcommand{\R}{\mathbb{R}}
\newcommand{\xc}{\operatorname{xc}}
\newcommand{\rk}{\operatorname{rk}}
\newcommand{\conv}{\text{conv}}

\newcommand{\cl}{\operatorname{cl}}

\newcommand{\T}{\mathcal{T}}
\newcommand{\tree}{\tau}   

\title{Near-optimal extended formulations for regular matroids}
\author{
Manuel Aprile\\[4pt]
\small Department of Mathematics, University of Padua\\
\small Via Trieste 63, I-35121 Padua, Italy\\
\small \texttt{manuel.aprile@unipd.it}
}
\date{}

\begin{document}

\maketitle

\begin{abstract}
     Aprile and Fiorini (2022) gave the first polynomial-size extended formulation of the independence polytope of regular matroids, of size $O(n^6)$. In this paper, we improve on this by obtaining an extended formulation of size $O(r\cdot n)$ for a regular matroid on $n$ elements and rank $r$. This matches the best known bounds for graphic matroids by Wong and Martin, and is tight up to polylogarithmic factors in the worst case, by recent results of Pelleriti and Pokutta. Our proof combines ideas of Aprile and Fiorini with a new gadget for the 3-sum of matroids, which leads to a cleaner construction.
\end{abstract}

\section{Introduction}

Given polytopes \(P\) and \(Q\), we say that \(Q\) is an \emph{extension} of \(P\) if it projects down to \(P\) via a linear transformation (most often, this will be just an orthogonal projection). A linear description of \(Q\), together with the projection, is called an \emph{extended formulation} of \(P\). The \emph{extension complexity} of \(P\), denoted by \(\xc(P)\), is the smallest number of facets of an extension of \(P\).

Given a matroid \(M\), its base (resp.\ independence) polytope is the convex hull of all the incidence vectors of bases (resp.\ independent sets) of \(M\). We denote them by \(B(M)\) and \(P(M)\), respectively. Their extension complexities are closely related: \(B(M)\) is a face of \(P(M)\), while
\[
   P(M)=\{x\in\mathbb{R}^{E(M)}:\exists y\in B(M),\ 0\le x\le y\}.
\]
Consequently,
\[
   \xc(B(M))\le \xc(P(M))
   \le \xc(B(M))+2|E(M)|.
\]
We will therefore focus on the independence polytope and write simply \(P(M)\).

While general matroids can have exponential extension complexity \cite{Rothvoss2013}, there has been considerable interest in bounding \(\xc(P(M))\) when \(M\) belongs to a special class of matroids; see, e.g., \cite{Aprile2022Protocols, Aprile_Fiorini_Huynh_Joret_Wood_2021,   ConfortiKaibelWalterWeltge2015, iwata2016extended}. For graphic and cographic matroids, this dates back to the extended formulations for the spanning tree polytope given by Wong \cite{Wong1980} and Martin \cite{Martin1991}. These imply an \(O(n^2)\) bound for graphic and cographic matroids on \(n\) elements. A natural generalization is the class of regular matroids, namely the matroids that can be represented over the reals by a totally unimodular matrix.

The existence of a polynomial-size formulation for regular matroids was established by Aprile and Fiorini \cite{AprileFiorini2022}, after earlier stronger claims were shown to contain fundamental errors; see also \cite{KaibelLeeWalterWeltge2020, gurjar2017extended}. They proved that
$   \xc(P(M))=O(n^6)$
for every regular matroid \(M\) on \(n\) elements. In this paper, we substantially improve this bound, showing the following:
\begin{theorem}\label{thm:main}
    Let $M$ be a regular matroid on $n$ elements and of rank $r$. Then \[
   \xc(P(M))
   =O\!\left(r\cdot n\right).
\]
\end{theorem}

We remark that the bound generalizes the corresponding bound for graphic matroids from Martin and Wong.

Our approach builds on \cite{AprileFiorini2022}, improving some of its crucial steps, while also simplifying the proof. Here, and later when needed, we recall the notions and results that are necessary for our argument; for the remaining details of the original construction we refer the reader to \cite{AprileFiorini2022}. As in many results on regular matroids, the starting point is Seymour's celebrated decomposition theorem \cite{seymour1980decomposition}, which states that every regular matroid can be obtained from graphic matroids, cographic matroids, and copies of a certain ten-element matroid \(R_{10}\), by means of \(1\)-, \(2\)-, and \(3\)-sums, whose definitions are recalled in the next section.

We will focus on the \(3\)-sum operation. Indeed, it is not hard to see that, if $M$ is the 1-sum or the 2-sum of two matroids $M_1$, $M_2$, then $\xc(P(M))\leq \xc(P(M_1))+\xc(P(M_2))$ (see \cite[Lemma~1]{AprileFiorini2022}). This, together with simple bounds on the size of $M_1$, $M_2$ allows one to polynomially bound the extension complexity via induction. However, a similar bound for the case when $M$ is a 3-sum is not known: we only know bounds with coefficients larger than 1, and such bounds alone do not yield a polynomial estimate when recursively applied along an arbitrary decomposition tree. Circumventing this leads to several difficulties.

The first key ingredient in Aprile and Fiorini \cite{AprileFiorini2022}
is the asymmetric bound
\begin{equation}\label{eq:asymm}
  \xc(P(M))
  \le 2\xc(P(M_1))+16\xc(P(M_2)).
\end{equation}

Further results allow one to bring down the first coefficient from 2 to 1 when $M_1$ is graphic or cographic and a specific extended formulation of $P(M_1)$ is used; this, together with a refinement of Seymour's decomposition called balanced star decomposition, which ensures that the \lq\lq expensive'' side $M_2$ is not too large, leads to the desired polynomial bound via induction. 

The key contribution in simplifying all of this and improving the bound lies in a gadget that captures the interaction between the two parts of a 3-sum in a cleaner, more efficient way. First, this lowers the second coefficient from $16$ to 3 in \eqref{eq:asymm}, as the gadget gives an extended formulation using two copies of $P(M_1)$ (exactly as the previous formulation) and three copies of $P(M_2)$, plus a few extra variables and equality constraints (see Theorem \ref{thm:3chan} below). More importantly, the new formulation treats the two parts of the 3-sum in a similar way, i.e. the copies of $P(M_2)$ appear in the same form as those of $P(M_1)$, whereas the formulation leading to \eqref{eq:asymm} used eight different minors of $M_2$ combined via Balas union. This allows us to re-use this construction iteratively and construct the extended formulation one 3-sum at a time, starting from basic pieces, without the balanced star decomposition.

\subsection*{Related work}
A virtual extended formulation of a polytope \(P\) consists of extended formulations of two polytopes \(Q,R\) satisfying \(P+Q=R\), and its size is the sum of their sizes.
Hertrich, Kober and Loho~\cite{hertrich2026arithmetic} construct arithmetic circuits of size $O(n^3)$ for the basis generating polynomial of a regular matroid on $n$ elements. Via tropicalization and the connection between neural networks and virtual extended formulations~\cite{hertrich2026neural}, this yields a virtual extended formulation of the base polytope of size $O(n^3)$. This was the first example where virtual extended formulations beat the best known ordinary ones (of size $O(n^6)$ from \cite{AprileFiorini2022}). Since virtual extension complexity is at most ordinary extension complexity, Theorem~\ref{thm:main} improves on this bound as well. The author believes that the construction in this paper also leads to smaller circuits or neural networks, but the bottleneck seems to lie in the graphic case: the best known ReLU network computing the value of a minimum spanning tree of a graph $G$ has size $O(|V(G)|^3)$ (\cite{hertrich2025relu}, see also~\cite{fomin2016subtraction}) which is larger than $O(|V(G)|\,|E(G)|)$ for sparse graphs.

Another approach is given in~\cite{Aprile2022Protocols}: the base polytope of any matroid has an extended formulation whose size depends linearly on its hitting number, the minimum number of vertices meeting every facet. It was proposed there to apply this to certain ``maximal'' regular matroids, in order to avoid Seymour's decomposition. However, recent results by Pokutta (see \cite{lemmata:2612.00018}) show that there are maximal regular matroids with exponential hitting number, so this approach cannot give a polynomial bound for regular matroids. To our knowledge, Seymour's decomposition remains the only known route to such a bound.

Finally, recently Pokutta and Pelleriti \cite{lemmata:2612.00025} obtained a lower bound of $\Omega(n^3/\log^7 n)$ on the extension complexity of the spanning tree polytope of the complete graph on $n$ vertices. This is major progress on a well-known open problem, see e.g.~\cite{khoshkhah2018combinatorial}, and almost closes the gap with Martin's and Wong's formulations. Moreover, this also implies that the bound in Theorem \ref{thm:main} cannot be improved on, apart from logarithmic factors.

   
\section{Preliminaries}
 We refer to \cite{oxley2006matroid} for basic matroid theory that is not recalled here. A matroid is \emph{binary} if it can be represented by a matrix over $\mathbb F_2$, and \emph{regular} if it can be represented over every field, or equivalently by a totally unimodular matrix over $\mathbb R$. Regular matroids are binary, and graphic and cographic matroids are regular. Several results below hold for all binary matroids, and we state them in that generality. We write $M(G)$ (resp. $M^*(G)$)  for the graphic (resp. cographic) matroid associated with a graph $G$. Whenever convenient, for a set $A$ and an element $b$ we write $A+b$ for $A\cup \{b\}$ and $A-b$ for $A\setminus \{b\}$. 

A \emph{cycle} of a matroid is a (possibly empty) disjoint union of circuits. A binary matroid is determined by its cycles: if $A$ is a matrix over $\mathbb F_2$ representing it, the cycles are exactly the supports of the vectors in the kernel of $A$. In particular, the symmetric difference of two cycles is a cycle.

Let $M_1,M_2$ be binary matroids and let $X:=E(M_1)\cap E(M_2)$. Following \cite{seymour1980decomposition}, we denote by $M_1\triangle M_2$ the binary matroid on the ground set $E(M_1)\triangle E(M_2)$ whose cycles are the sets of the form $C_1\triangle C_2$, where $C_i$ is a cycle of $M_i$ for $i=1,2$ and $C_1\triangle C_2\subseteq E(M_1)\triangle E(M_2)$, that is, $C_1\cap X=C_2\cap X$. We write:
\begin{itemize}
\item $M=M_1\oplus_1M_2$, the \emph{$1$-sum}, if $X=\varnothing$ and $E(M_1),E(M_2)\neq\varnothing$;
\item $M=M_1\oplus_2M_2$, the \emph{$2$-sum}, if $X=\{e\}$, where $e$ is neither a loop nor a coloop of $M_1$ or $M_2$, and $|E(M_1)|,|E(M_2)|\ge3$;
\item $M=M_1\oplus_3M_2$, the \emph{$3$-sum along $X$}, if $X$ is a \emph{triangle} (that is, a $3$-element circuit) of both $M_1$ and $M_2$ that contains no cocircuit of $M_1$ or $M_2$, and $|E(M_1)|,|E(M_2)|\ge7$.
\end{itemize}

Moreover, $\rk(M_1\oplus_2M_2) = \rk(M_1)+\rk(M_2)-1$, and $\rk(M_1\oplus_3 M_2) = \rk(M_1)+\rk(M_2)-2$, where $\rk(N)$ denotes the rank of matroid $N$ (we use $\rk_N$ for the rank function of $N$ where needed).
Recall that a matroid is \emph{connected} if it is not a $1$-sum, and \emph{$3$-connected} if it is neither a $1$-sum nor a $2$-sum.

We will be mostly interested in $3$-sums. Some of our constructions treat the three elements of a triangle differently, so we will fix their order and write $T=\{a_T,b_T,c_T\}$, or simply $T=\{a,b,c\}$ for the triangle along which a $3$-sum is taken.

In the following, let $M$ be a matroid on ground set $E$.
Throughout the paper we consider loopless matroids, since a loop corresponds to a variable of $P(M)$ that is set to 0. 
For $X\subseteq E$, the restriction $M|X$ is the matroid
on ground set $X$ whose independent sets are those
independent sets of $M$ that are contained in $X$.
The deletion of $X$ from $M$ is
the matroid $M\setminus X:=M|(E\setminus X)$.
We write $M\setminus e$ instead of $M\setminus\{e\}$.
Recall that a flat $F\subseteq E$ is a subset of elements that is maximal with respect to its rank. A flat $F$ is connected
if $M|F$ is connected. The closure of a subset $X\subseteq E$, denoted by $\cl(X)$, is the smallest flat containing $X$.



We will also use the following elementary property of $2$- and
$3$-sums. The $3$-sum case appears in
\cite{AprileFiorini2022}; we include a proof covering both cases.
\begin{observation}\label{obs:sides}
Let $M=M_1\oplus_tM_2$ with $t\in\{2,3\}$, let $X:=E(M_1)\cap E(M_2)$, and let $F\subseteq E(M_i)\setminus X$ for some $i\in\{1,2\}$. Then $F$ is independent in $M$ if and only if it is independent in $M_i$. Consequently, $F$ has the same rank in $M$ and in $M_i$, and $F$ is a circuit (in particular, a triangle) of $M$ if and only if it is one of $M_i$.
\end{observation}

\begin{proof}
By symmetry let $i=1$. A set is dependent if and only if it contains a nonempty cycle, so it suffices to show that $M$ and $M_1$ have the same cycles contained in $E(M_1)\setminus X$. A cycle $C_1$ of $M_1$ disjoint from $X$ is a cycle of $M$: take $C_2=\varnothing$. Conversely, a cycle $C_1\triangle C_2$ of $M$ contained in $E(M_1)\setminus X$ has $C_2\subseteq X$. If $t=2$, $X$ is a single element that is not a loop, so $C_2=\varnothing$. If $t=3$, $X$ is a triangle, so $C_2\in\{\varnothing,X\}$. In both cases $C_1\triangle C_2$ is a cycle of $M_1$, since the symmetric difference of two cycles is a cycle. The last part of the statement follows, since the rank of $F$ is the size of a largest independent subset, and circuits are the minimal dependent sets.
\end{proof}

We conclude the preliminaries with the description of $P(M)$
that will be used in the proof. For $x\in\R^E$ and $F\subseteq E$,
write $x(F):=\sum_{e\in F}x_e$.
Edmonds \cite{edmonds1971matroids} showed that
\[
P(M)=\bigl\{x\in\R^E:\ x\ge\mathbf 0,\ x(F)\le\rk(F)\ \text{for every } F\subseteq E\bigr\},
\]
and since $\rk(F)=\rk(\cl(F))$, it suffices to impose the rank inequalities for flats. In fact, the following refinement holds, see for instance \cite[Chapter~40]{Schrijver2003}.

\begin{lemma}\label{lem:connectedflats}
If $x\ge0$ satisfies
\[
  x(F)\le \rk(F)
\]
for every connected flat $F$ of $M$, then $x\in P(M)$.
\end{lemma}

\section{Three channel gadget}
In this section, we introduce the gadget that is used in the proof of Theorem \ref{thm:main}: it gives an extended formulation for the 3-sum of two matroids, which will be used iteratively.
In the following, let $M_1$ and $M_2$ be loopless binary matroids whose ground sets intersect in a triangle
\(
T=\{a,b,c\},
\)
and let $M=M_1\oplus_3 M_2$ be their $3$-sum. Let $E_i:=E(M_i)\setminus T$.  Thus
\(
E(M)=E_1\dot\cup\,E_2.
\)

We first recall some useful facts on the flats of $M$ from \cite{AprileFiorini2022}. 

\begin{theorem}[Connected flats of a $3$-sum]\label{thm:AFflat}
Let $F$ be a connected flat of $M$.  Then one of the following holds.
\begin{enumerate}
\item $F$ is contained in one side; on that side it is a connected flat.
\item There are connected flats $F_j$ of $M_j$ such that
$F=F_1\triangle F_2$, $F_1\cap T=F_2\cap T=\{t\}$
for some $t\in T$, and
$\rk_M(F)=\rk_{M_1}(F_1)+\rk_{M_2}(F_2)-1$.
\item There are connected flats $F_j$ of $M_j$ such that
$F=F_1\triangle F_2$, $F_1\cap T=F_2\cap T=T$,
and
$\rk_M(F)=\rk_{M_1}(F_1)+\rk_{M_2}(F_2)-2$.
\end{enumerate}
\end{theorem}

Let us now describe the gadget. For every independent set $I_2\subseteq E_2$ of $M_2$,
we have
\[
\cl_{M_2}(I_2)\cap T\in
\Lambda:=\{\varnothing,\{a\},\{b\},\{c\},T\}.
\]
Indeed, since $T$ is a circuit, each of its elements lies
in the closure of the other two. Thus, if
$\cl_{M_2}(I_2)$ contains two elements of $T$, it contains
the third as well.
We call the elements of $\Lambda$ \emph{states}.
The gadget has one variable for each state: we write $\lambda=(\lambda_0,\lambda_a,\lambda_b,\lambda_c,\lambda_T)\in\R^5$, where $\lambda_0$, $\lambda_a$, $\lambda_b$, $\lambda_c$, $\lambda_T$ correspond to the states $\varnothing$, $\{a\}$, $\{b\}$, $\{c\}$, $T$ respectively. We always assume
\begin{equation}
\label{eq:sumlambda}
\lambda_0+\lambda_a+\lambda_b+\lambda_c+\lambda_T=1.
\end{equation}
We stress that variables \(\lambda\) are unrestricted in sign. 
For $t\in T$, let $e_t\in\R^T$ be the standard unit vector whose $t$-coordinate
is $1$ and whose other coordinates are $0$.
Define the vectors $z',z'',y^a,y^b,y^c\in\R^T$ by
\begin{align*}
z'&=(\lambda_a+\lambda_T)e_a+(\lambda_b+\lambda_T)e_b+\lambda_c e_c,\\
z''&=\lambda_a e_a+(\lambda_b+\lambda_T)e_b+(\lambda_c+\lambda_T)e_c,\\
y^a&=(\lambda_0+\lambda_b+\lambda_c)e_a+(\lambda_0+\lambda_a)e_b,\\
y^b&=(\lambda_0+\lambda_b)e_a+(\lambda_0+\lambda_a+\lambda_c)e_b,\\
y^c&=(\lambda_0+\lambda_c)e_b+(\lambda_0+\lambda_a+\lambda_b)e_c.
\end{align*}
 The vectors $z',z''$ will be used on the side of $M_1$, and the vectors $y^a,y^b,y^c$ on the side of $M_2$.
 
Let $\lambda$ be the unit vector corresponding to a state $s$; then each of these vectors is the incidence vector of a subset of $T$. We denote these subsets by $Z'(s)$, $Z''(s)$, $Y^a(s)$, $Y^b(s)$, $Y^c(s)$, so that $z'=\chi^{Z'(s)}$, $z''=\chi^{Z''(s)}$ and $y^t=\chi^{Y^t(s)}$ for $t\in T$. Reading them off the definitions gives the following table.
\begin{equation}\label{eq:gadget-table}
\begin{array}{c|cc|ccc}
s&Z'(s)&Z''(s)&Y^a(s)&Y^b(s)&Y^c(s)\\
\hline
\varnothing&\varnothing&\varnothing&\{a,b\}&\{a,b\}&\{b,c\}\\
\{a\}&\{a\}&\{a\}&\{b\}&\{b\}&\{c\}\\
\{b\}&\{b\}&\{b\}&\{a\}&\{a\}&\{c\}\\
\{c\}&\{c\}&\{c\}&\{a\}&\{b\}&\{b\}\\
T&\{a,b\}&\{b,c\}&\varnothing&\varnothing&\varnothing
\end{array}
\end{equation}
Note that $Z'(s)=Z''(s)$ unless $s=T$. 
The definitions and \eqref{eq:sumlambda} give
\begin{equation}
\label{eq:cancel-singletons}
z'_a+y^a_a=1,\qquad
z'_b+y^b_b=1,\qquad
z''_c+y^c_c=1,
\end{equation}
and
\begin{equation}
\label{eq:cancel-total}
z'(T)+y^a(T)=2.
\end{equation}
Indeed, for example,
\(
z'_a+y^a_a
=\lambda_a+\lambda_T+\lambda_0+\lambda_b+\lambda_c=1,
\)
and the other identities are equally immediate. 

The next Lemma shows how to apply the gadget.
 
\begin{lemma}[Gadget]\label{lem:gadget}
Let $\lambda\in\R^5$ satisfy \eqref{eq:sumlambda}, and let $z',z'',y^a,y^b,y^c$ be defined as above.
\begin{enumerate}[(a)]
\item Let $x_1\in\R^{E_1}$ and $x_2\in\R^{E_2}$ be such that
\begin{align}
(x_1,z')   &\in P(M_1), \qquad
(x_1,z'')  \in P(M_1),\label{eq:M1}\\
(x_2,y^a)  &\in P(M_2), \qquad
(x_2,y^b)  \in P(M_2), \qquad
(x_2,y^c)  \in P(M_2).\label{eq:M2}
\end{align}
Then $(x_1,x_2)\in P(M)$.
\item Let $I$ be an independent set of $M$, let $I_i:=I\cap E_i$ for $i=1,2$, and let $s:=\cl_{M_2}(I_2)\cap T$. Then $I_1\cup Z'(s)$ and $I_1\cup Z''(s)$ are independent in $M_1$, and $I_2\cup Y^t(s)$ is independent in $M_2$ for every $t\in\{a,b,c\}$.
\end{enumerate}
\end{lemma}
 
\begin{proof}
(a) Let $x=(x_1,x_2)$. It is nonnegative by \eqref{eq:M1}--\eqref{eq:M2}, so by Lemma~\ref{lem:connectedflats} it is enough to verify the rank inequality of every connected flat $F$ of $M$.
 
If $F$ is contained in one summand, then its rank inequality follows from any of the corresponding memberships in \eqref{eq:M1} or \eqref{eq:M2}, since $\rk_M(F)=\rk_{M_i}(F)$ by Observation \ref{obs:sides}.
 
Otherwise, Theorem~\ref{thm:AFflat} gives connected flats $F_i$ of $M_i$ such that
$F=F_1\triangle F_2$,
$X:=F_1\cap T=F_2\cap T$,
where either $X$ is a singleton or $X=T$, and
\begin{equation}
\label{eq:rankcorrection}
\rk_M(F)=\rk_{M_1}(F_1)+\rk_{M_2}(F_2)-\delta,
\end{equation}
with $\delta=1$ when $X$ is a singleton and $\delta=2$ when $X=T$.
Choose $z^*\in\{z',z''\}$ and $t\in\{a,b,c\}$ as follows:
\[
\begin{array}{c|cc}
X&z^*&t\\
\hline
\{a\}&z'&a\\
\{b\}&z'&b\\
\{c\}&z''&c\\
T&z'&a
\end{array}
\]
Applying the rank inequalities of $F_1$ and $F_2$ to the points $(x_1,z^*)$ and $(x_2,y^t)$ respectively, and adding them, gives
\[
x(F)+z^*(X)+y^t(X)
\le
\rk_{M_1}(F_1)+\rk_{M_2}(F_2).
\]
By \eqref{eq:cancel-singletons}--\eqref{eq:cancel-total}, $z^*(X)+y^t(X)=\delta$. Using \eqref{eq:rankcorrection} and cancelling $\delta$ yields $x(F)\le \rk_M(F)$.
\smallskip
 
(b) Each $I_i$ is independent in $M_i$ by Observation \ref{obs:sides}, and $s\in\Lambda$ by the discussion before \eqref{eq:sumlambda}.
We first claim that $I_2\cup Y^t(s)$ is independent in $M_2$ for every $t\in\{a,b,c\}$. This is immediate if $s=T$. Note that, by definition of closure, $I_2+u$ is independent whenever $u\not\in \cl_{M_2}(I_2)$.
 If $s$ is a singleton, say $s=\{a\}$, the table adds only one of the other two elements of $T$, and neither of them lies in $\cl_{M_2}(I_2)$.
Finally, let $s=\varnothing$. Then the table adds a two-element subset of $T$, and we argue that this preserves independence.  Suppose for a contradiction that $I_2+a+b$ contains a circuit $C$; the case $\{b,c\}$ is analogous. Since $I_2+a$ and $I_2+b$ are independent, $C$ must contain both $a$ and $b$. Then $C\triangle T\subseteq I_2+c$ is a nonempty cycle, but this contradicts the independence of $I_2+c$.

We next claim that $I_1\cup Z$ is independent in $M_1$
for every independent subset $Z$ of $s$ (hence in particular for $Z'(s)$ and $Z''(s)$). Suppose for a contradiction that $C_1\subseteq I_1\cup Z$ is a circuit of $M_1$.
Since both $I_1$ and $Z$ are independent, $C_1$ meets both
$I_1$ and $Z$.

For every $t\in C_1\cap T$, we have
$t\in s\subseteq\cl_{M_2}(I_2)$, so there is a circuit
$C_t\subseteq I_2+t$ containing $t$.
Let $C_2$ be the symmetric difference of all these circuits, i.e. $C_2:=\mathop{\triangle}_{t\in C_1\cap T} C_t$.
Since $M_2$ is binary, $C_2$ is a cycle of $M_2$.
Moreover, since $C_t\cap T=\{t\}$ for every
$t\in C_1\cap T$, we have
\[
C_2\cap T=C_1\cap T.
\]
By the definition of the $3$-sum, $C_1\triangle C_2$
is a cycle of $M$. Moreover, it is nonempty, since it
contains $C_1\setminus T$, and is contained in
$I_1\cup I_2$, a contradiction with the independence of $I$.

The claim follows, and since $Z'(s)$ and $Z''(s)$
are independent subsets of $s$ by
Table~\eqref{eq:gadget-table}, this concludes the proof.
\end{proof}
 
As a warm up to the general proof, we now show how the gadget leads to an improvement of \eqref{eq:asymm}.
 
\begin{theorem}\label{thm:3chan}
Let $M=M_1\oplus_3 M_2$. Then
\[
\xc(P(M))\leq 2\xc(P(M_1))+3\xc(P(M_2)).
\]
\end{theorem}
 
\begin{proof}
Consider the set $Q$ of points $(x_1,x_2)\in\R^{E_1}\times\R^{E_2}$ for which there is $\lambda\in\R^5$ satisfying \eqref{eq:sumlambda}, \eqref{eq:M1}, \eqref{eq:M2}, with $z',z'',y^a,y^b,y^c$ defined as above.
By Lemma~\ref{lem:gadget}(a), $Q$ is contained in $P(M)$.
Conversely, let $I$ be an independent set of $M$, and let $s:=\cl_{M_2}(I\cap E_2)\cap T$. Take $\lambda$ to be the unit vector corresponding to $s$. Then $z'=\chi^{Z'(s)}$, $z''=\chi^{Z''(s)}$ and $y^t=\chi^{Y^t(s)}$ for $t\in T$, so \eqref{eq:M1}--\eqref{eq:M2} hold for $(x_1,x_2)=\chi^I$ by Lemma~\ref{lem:gadget}(b), hence $(x_1,x_2)\in Q$. By convexity, we have $Q=P(M)$.

The bound on $\xc(P(M))$ follows, since $Q$ is described by an extended formulation consisting of two copies of any extended formulation of $P(M_1)$ (which share variables $x_1$) and three copies of any extended formulation of $P(M_2)$ (which share variables $x_2$), together with equations defining $z',z'',y^a,y^b,y^c$, including \eqref{eq:sumlambda}.
\end{proof}

 \section{Good formulations and the proof of Theorem \ref{thm:main}}\label{sec:main}

The factor $2$ in Theorem~\ref{thm:3chan} comes from the two conditions~\eqref{eq:M1}, that is, from using two copies of an extended formulation of $P(M_1)$ to describe
\[
Q_1:=\{(x_1,z',z'')\in\R^{E_1}\times\R^T\times\R^T:\ (x_1,z')\in P(M_1),\ (x_1,z'')\in P(M_1)\}.
\]
Notice that the two copies $z',z''$ corresponding to $T$ must be tied to the same coordinates $x_1$ on the rest of $M_1$. So, if $M_1$ is itself built from smaller matroids, these two copies must already be present in the formulation built so far, and carried along until the $3$-sum along $T$ is performed. We will say that a triangle is \emph{marked} in such a formulation if it has two copies of its coordinates.

Moreover, the proof of Theorem~\ref{thm:3chan} does not need $Q_1$ exactly. Any polytope $R_1$ works, provided that $R_1\subseteq Q_1$, which is what part~(a) of Lemma~\ref{lem:gadget} needs, and that $R_1$ contains every $0/1$ point $(\chi^{I_1},\chi^{Z'},\chi^{Z''})$ such that $I_1\cup Z'$ and $I_1\cup Z''$ are independent in $M_1$ and either $Z'=Z''$ or $(Z',Z'')=(\{a,b\},\{b,c\})$, which is what part~(b) needs.  The same situation appears in \cite{AprileFiorini2022}, where a pair of polytopes satisfying these two requirements was introduced, together with an extended formulation of size $O(|E(M_1)|^2)$ when $M_1$ is graphic or cographic\footnote{We recall that an extended formulation of a pair of polyhedra $(P,Q)$, with $P\subseteq Q$, is a description of polyhedron whose projection is sandwiched between $P$ and $Q$.}. Below (see Lemmas~\ref{lem:graphic} and~\ref{lem:cographic})  we improve this to $O(\rk(M_1)|E(M_1)|)$. For graphic matroids this already follows from \cite{AprileFiorini2022}, while for cographic matroids it requires an additional argument. Combined with our gadget, this gives
\[
\xc(P(M))\leq c\bigl(\rk(M_1)|E(M_1)|\bigr)+3\xc(P(M_2))
\]
for some constant $c$.

In \cite{AprileFiorini2022} an analogous bound, with $16$ instead of $3$, is extended to a star of $3$-sums around $M_1$ by marking all the triangles of the center at once. The leaves of the star, which are arbitrary regular matroids, are then handled by induction. Since the factor in front of the branches multiplies their whole extension complexity at every level of the recursion, this requires balanced decompositions and leads to the bound $O(n^6)$. Replacing $16$ with $3$ in that argument would already improve the exponent from 6 to $\log_2 6=2.58...$, but it is possible to do better.

To obtain Theorem~\ref{thm:main}, we use the fact that the construction based on the new gadget is compatible with itself.  For polytope $R$, we use the same notion as in \cite[Section~4.4]{AprileFiorini2022}; we recall it in Definition~\ref{def:good}, and call such formulations \emph{good}. These formulations keep two copies of some marked triangles, along which further $3$-sums will be taken. Proposition~\ref{prop:composition} shows that gluing a good formulation, on the \lq\lq cheap'' side with coefficient~$1$, to a good formulation, on the \lq\lq expensive'' side with coefficient~$3$, yields again a good formulation, for the marked triangles that are still to be used. We can then build a formulation of $P(M)$ along Seymour's decomposition tree one $3$-sum at a time. The matroid built so far always stays on the cheap side, and the expensive side is always a single graphic or cographic piece. Each piece is paid for at most three times, the factor~$3$ never compounds, and the total size is $O\bigl(\sum_p\rk(M_p)|E(M_p)|\bigr)=O(\rk(M)\,|E(M)|)$, where $M_p$ denote the basic pieces of the 3-sum. 

\subsection*{Good formulations}

\begin{definition}[Good formulation {\cite[Section~4.4]{AprileFiorini2022}}]\label{def:good}
Let $M$ be a matroid, let $\T$ be a family of pairwise disjoint triangles of $M$ (we call them \emph{marked} triangles), and let $E_0:=E(M)\setminus\bigcup\T$. We use vectors
$x=\bigl(x^0,(x^{T'},x^{T''})_{T\in\T}\bigr)\in \R^{E^+}$, where  $x^0\in\R^{E_0}$,\ $x^{T'}$,$x^{T''}\in\R^{T}$ for each $T\in \T$, and $E^+= E_0\cup\bigcup_{T\in\T}(T'\cup T'')$,
that is, each triangle of $\T$ has two copies $T'$ and $T''$. A \emph{choice} selects $T^*\in\{T',T''\}$ for every $T\in\T$; it turns $x$ into the vector $x^*:=(x^0,(x^{T^*})_{T\in\T})\in\R^{E(M)}$. Let
\[
Q_\T(M):=\{x:\ x^*\in P(M)\text{ for every choice}\}.
\]
Call a $0/1$ vector $x$ \emph{admissible} (for $(M, \T)$) if $x^*$ is the incidence vector of an independent set of $M$ for every choice, and, for every $T\in\T$, either $x^{T'}=x^{T''}$ or $(x^{T'},x^{T''})=(\chi^{\{a_T,b_T\}},\chi^{\{b_T,c_T\}})$. Let
\[
P_\T(M):=\conv\{x:\ x\text{ admissible}\}.
\]
A \emph{$\T$-good formulation} of $M$ is an extended formulation of a polytope $R$ with $P_\T(M)\subseteq R\subseteq Q_\T(M)$. 
\end{definition}

We remark that, for $\T=\varnothing$, both polytopes equal $P(M)$, so a $\varnothing$-good formulation is just an extended formulation of $P(M)$.


\begin{proposition}[One-sided composition]\label{prop:composition}
Let $M=M_1\oplus_3M_2$ along triangle $T$. For $i=1,2$ let $\T_i$ be a family of triangles of $M_i$ such that $\T_i\cup\{T\}$ is pairwise disjoint and $T\notin\T_i$. If $M_1$ has a $(\T_1\cup\{T\})$-good formulation of size $L_1$ and $M_2$ has a $\T_2$-good formulation of size $L_2$, then $M$ has a $(\T_1\cup\T_2)$-good formulation of size at most $L_1+3L_2$.
\end{proposition}

\begin{proof}
Let $R_1$ and $R_2$ be the projections of the given formulations, so that $P_{\T_1\cup\{T\}}(M_1)\subseteq R_1\subseteq Q_{\T_1\cup\{T\}}(M_1)$ and $P_{\T_2}(M_2)\subseteq R_2\subseteq Q_{\T_2}(M_2)$. Clearly, the triangles of $\T_1\cup\T_2$ are pairwise disjoint triangles of $M$ (see Observation \ref{obs:sides}). 

Recall that $E_i=E(M_i)\setminus T$ for $i=1,2$.
We write a vector in the space of $P_{\T_1\cup\T_2}(M)$
and $Q_{\T_1\cup\T_2}(M)$ as $x=(x^1,x^2)\in \R^{E^+}$, where $x^i$
collects the coordinates corresponding to $E_i$, with
two copies of the coordinates of each triangle in $\T_i$.
Thus we write the points of $R_1$ as $(x^1,z',z'')$
and those of $R_2$ as $(x^2,y)$, where
$z',z'',y\in\R^T$.

For a choice on $\T_1\cup\T_2$, let $x^{i*}\in\R^{E_i}$
be the vector obtained from $x^i$ by making the corresponding
choice on $\T_i$. Then $x^*=(x^{1*},x^{2*})$.


We construct the formulation as in the proof of
Theorem~\ref{thm:3chan}. Let $R$ be the set of $x=(x^1,x^2)\in \R^{E^+}$ for which there is $\lambda\in\R^5$ satisfying 
\eqref{eq:sumlambda} and such that, with $z',z'',y^a,y^b,y^c$ defined from $\lambda$ as in the gadget,
\begin{equation}\label{eq:compR}
(x^1,z',z'')\in R_1
\qquad\text{and}\qquad
(x^2,y^t)\in R_2\quad\text{for every } t\in T.
\end{equation}
Here $z'$ and $z''$ are placed on the copies $T'$ and $T''$, and $y^t$ on the coordinates of $T$ in $E(M_2)$. This uses one copy of the formulation of $R_1$, three copies of the formulation of $R_2$, and otherwise only equations. It remains to show $P_{\T_1\cup\T_2}(M)\subseteq R\subseteq Q_{\T_1\cup\T_2}(M)$.

\emph{Outer inclusion: $R\subseteq Q_{\T_1\cup\T_2}(M)$.} Let $x=(x^1,x^2)\in R$ with $\lambda$ as in \eqref{eq:compR}, and fix a choice on $\T_1\cup\T_2$. We must show $x^*=(x^{1*},x^{2*})\in P(M)$.
Since $(x^1,z',z'')\in R_1\subseteq Q_{\T_1\cup\{T\}}(M_1)$, we may apply the definition of $Q_{\T_1\cup\{T\}}(M_1)$ with the fixed choice on $\T_1$ and with $T'$, respectively $T''$, on $T$. This gives
\[
(x^{1*},z')\in P(M_1)\qquad\text{and}\qquad(x^{1*},z'')\in P(M_1).
\]
Since $(x^2,y^t)\in R_2\subseteq Q_{\T_2}(M_2)$, applying the definition with the fixed choice on $\T_2$ gives $(x^{2*},y^t)\in P(M_2)$ for every $t\in T$; note that the coordinates $y^t$ on $T$ are not affected by the choice.
These are the hypotheses \eqref{eq:M1}--\eqref{eq:M2} of Lemma~\ref{lem:gadget}(a) with $x_1=x^{1*}$ and $x_2=x^{2*}$, hence $(x^{1*},x^{2*})\in P(M)$.

\emph{Inner inclusion: $P_{\T_1\cup\T_2}(M)\subseteq R$.} Since $R$ is convex, it suffices to show that every admissible vector $x=(x^1,x^2)$ for $(M,\T_1\cup\T_2)$ lies in $R$. For every choice on $\T_1\cup\T_2$, $x^*$ is the incidence vector of an independent set $I$ of $M$. We write $I_i:=I\cap E_i$, so that $x^{i*}=\chi^{I_i}$; note that $I_i$ depends only on the choice on $\T_i$.

We first show that $\cl_{M_2}(I_2)$ does not depend on the choice. It suffices to compare two choices that differ on a single $\tilde T=\{a_{\tilde T},b_{\tilde T}, c_{\tilde T}\}\in\T_2$. If $x^{\tilde T'}=x^{\tilde T''}$, then $I_2$ is the same for both choices. Otherwise $(x^{\tilde T'},x^{\tilde T''})$ is the incidence vector of $(\{a_{\tilde T},b_{\tilde T}\},\{b_{\tilde T},c_{\tilde T}\})$, so the two sets are $X+a_{\tilde T}+b_{\tilde T}$ and $X+b_{\tilde T}+c_{\tilde T}$ for the same set $X$. Since $\tilde T$ is a triangle, both have closure $\cl_{M_2}(X\cup\tilde T)$.

Hence $s:=\cl_{M_2}(I_2)\cap T\in\Lambda$ is the same for
all choices. Let $\lambda$ be the unit vector corresponding
to $s$, so that
\[
 z'=\chi^{Z'(s)},\qquad
 z''=\chi^{Z''(s)},\qquad
 y^t=\chi^{Y^t(s)}\quad(t\in T).
\]

For every choice on $\T_1\cup\T_2$, the corresponding set
$I=I_1\cup I_2$ is independent in $M$ and satisfies
$\cl_{M_2}(I_2)\cap T=s$. By Lemma~\ref{lem:gadget}(b),
$ I_1\cup Z'(s),\quad I_1\cup Z''(s)$
are independent in $M_1$, and
 $I_2\cup Y^t(s)$
is independent in $M_2$ for every $t\in T$.


It remains to check the condition on the pairs of
coordinates at marked triangles. For the triangles in
$\T_1$ and $\T_2$, this follows from the admissibility
of $x$, since their coordinates are unchanged. For $T$,
Table~\eqref{eq:gadget-table} shows that $Z'(s)=Z''(s)$
unless $s=T$, in which case
\[
 (Z'(s),Z''(s))=(\{a,b\},\{b,c\}).
\]

Thus $(x^1,z',z'')$ is admissible for
$(M_1,\T_1\cup\{T\})$, and $(x^2,y^t)$ is admissible
for $(M_2,\T_2)$ for every $t\in T$. Consequently,
\[
 (x^1,z',z'')\in P_{\T_1\cup\{T\}}(M_1)\subseteq R_1 \qquad \mbox{ and }\qquad (x^2,y^t)\in P_{\T_2}(M_2)\subseteq R_2
 \;\,\,\mbox{for }\,t\in T.
\]

Therefore \eqref{eq:compR} holds, and $x\in R$.

\end{proof}

\subsection*{Tree decomposition}

In order to prove Theorem \ref{thm:main}, we now recall the precise notions regarding Seymour's decomposition. 
\begin{definition}[Decomposition tree]\label{def:dectree}
Let $M$ be a binary matroid. A \emph{decomposition tree} of $M$ is a tree $\tree$ whose nodes $p$ are labelled by binary matroids $M_p$ and whose edges $pq$ are labelled by triangles $T_{pq}\subseteq E(M_p)\cap E(M_q)$, such that:
\begin{enumerate}[(a)]
\item for every node $p$, the triangles $T_{pq}$, $pq\in E(\tree)$, are pairwise disjoint triangles of $M_p$;
\item the $3$-sums $M_p\oplus_3M_q$ along $T_{pq}$, $pq\in E(\tree)$, can be performed in any order, each step being a $3$-sum, and the result is $M$.
\end{enumerate}
If $\tree$ has at least two nodes, then every $M_p$ is part of a $3$-sum, so it contains a triangle and has at least $7$ elements.
\end{definition}

\begin{theorem}[Seymour's decomposition {\cite{seymour1980decomposition}}, {\cite[Proposition~C.1]{AprileFiorini2022}}]\label{thm:seymour}
Let $M$ be a regular matroid.
\begin{enumerate}[(i)]
\item If $M$ is not $3$-connected, then $M=M_1\oplus_tM_2$ for some $t\in\{1,2\}$ and some regular matroids $M_1,M_2$ with fewer elements than $M$.
\item If $M$ is $3$-connected and is neither graphic, nor cographic, nor isomorphic to $R_{10}$, then $M$ has a decomposition tree with at least two nodes in which every $M_p$ is either
  \begin{itemize}
  \item graphic, $M_p=M(G_p)$ with $G_p$ connected, or
  \item cographic, $M_p=M^*(G_p)$ with $G_p$ $2$-connected, and every $T_{pq}$ is of the form $\delta(v)$ for vertices $v$ of degree $3$ forming a stable set of $G_p$.
  \end{itemize}
\end{enumerate}
\end{theorem}

We begin by showing that Proposition~\ref{prop:composition} allows us to construct good formulations of $M$ starting from good formulations of its pieces, with only a constant blow up in size. This is the main conceptual step toward Theorem \ref{thm:main}.

\begin{lemma}[Composing along a tree]\label{lem:treecomp}
Let $\tree$ be a decomposition tree of a binary matroid $M$, rooted at a node $\rho$, and for every node $p$ let $\mathcal C(p):=\{T_{pq}: q\text{ is a child of }p\}$. If every $M_p$ has a $\mathcal C(p)$-good formulation of size $L_p$, then
\[
\xc(P(M))\le L_\rho+3\sum_{p\neq\rho}L_p.
\]
\end{lemma}

The idea behind the families $\mathcal C(p)$ is the following. When a node is glued to its parent, it is on the expensive side of Proposition~\ref{prop:composition}, so the triangle towards its parent must not be marked. When it is later glued to one of its children, it is on the cheap side, so the triangle towards that child must be marked. The root has no parent, so $\mathcal C(\rho)$ consists of all its triangles involved in a 3-sum. 

\begin{proof}
We use induction on the number of nodes of $\tree$.

First, if $\tree$ has only one node, then $M=M_\rho$, and $\mathcal C(\rho)=\varnothing$ since $\rho$ has no children. A $\varnothing$-good formulation of $M_\rho$ is an extended formulation of $P(M)$, of size $L_\rho$.

Suppose now that $\tree$ has at least two nodes. Let $w$ be a child of $\rho$ and $T:=T_{\rho w}$. By~(b), the matroid
$M':=M_\rho\oplus_3M_w$
is a $3$-sum along $T$, and in particular $E(M_\rho)\cap E(M_w)=T$. The idea is to obtain a good formulation for $M'$ via Proposition~\ref{prop:composition}, and then apply induction to the smaller tree $\tree'$ where edge $\rho w$ has been contracted.

 We apply Proposition~\ref{prop:composition} with
\[
M_1:=M_\rho,\quad\T_1:=\mathcal C(\rho)\setminus\{T\},\qquad M_2:=M_w,\quad\T_2:=\mathcal C(w).
\]
The hypotheses hold. Since $w$ is a child of $\rho$, the given formulation of $M_\rho$ is $(\T_1\cup\{T\})$-good. Since $\rho$ is the parent of $w$, $T\notin\mathcal C(w)$. By~(a), both $\T_1\cup\{T\}$ and $\T_2\cup\{T\}$ are families of pairwise disjoint triangles. We obtain a $\mathcal C'$-good formulation of $M'$ of size at most $L_\rho+3L_w$, where
\[
\mathcal C':=\bigl(\mathcal C(\rho)\setminus\{T\}\bigr)\cup\mathcal C(w).
\]
It now remains to check that the new tree $\tree'$, obtained from $\tree$ by contracting the edge $\rho w$ into a new node $\rho'$ labelled with $M'$, is a decomposition tree of $M$. Every other node and edge keeps its label; in particular, the edges at $\rho'$ are the edges of $\tree$ at $\rho$ or at $w$ other than $\rho w$. We root $\tree'$ at $\rho'$. The children of $\rho'$ are the children of $\rho$ other than $w$, together with the children of $w$, so the family of triangles towards the children of $\rho'$ is exactly $\mathcal C'$. Every other node has the same children as before. Hence every node of $\tree'$ has a good formulation for the triangles towards its children, with $L_{\rho'}:=L_\rho+3L_w$.

It is easy to check that $\tree'$ satisfies (a) and (b) with the same matroid $M$. Conditions (a) at the other nodes are unchanged; we check (a) at $\rho'$ and (b).
\begin{itemize}
 \item Condition~(a) at $\rho'$ holds because the triangles at $\rho'$ are exactly those in $\mathcal C'$, which form a family of pairwise disjoint triangles of $M'$ by Proposition~\ref{prop:composition}.
\item Condition~(b) holds for $\tree'$: performing the $3$-sums of $\tree'$ in some order is the same as performing those of $\tree$ in an order that starts with $\rho w$.
\end{itemize}

Finally, since $\tree'$ has one node fewer than $\tree$, the induction hypothesis gives
\[
\xc(P(M))\le L_{\rho'}+3\sum_{p\neq\rho,w}L_p\le L_\rho+3L_w+3\sum_{p\neq\rho,w}L_p=L_\rho+3\sum_{p\neq\rho}L_p.\qedhere
\]
\end{proof}

\subsection*{Graphic and cographic pieces}
We now prove that the basic pieces of the decomposition have good extended formulations of the desired size. 

\begin{lemma}[Graphic pieces {\cite[Proposition~5]{AprileFiorini2022}}]\label{lem:graphic}
There is a constant $c_g$ such that, for every connected graph $G$ and every family $\T$ of pairwise disjoint triangles of $M:=M(G)$, $M$ has a $\T$-good formulation of size at most $c_g\rk(M)|E(M)|$.
\end{lemma}

\begin{proof}
The triangles of $M(G)$ are the $3$-cycles of $G$. Proposition~5 of \cite{AprileFiorini2022} gives a $\T$-good formulation of size $O(|V(G)|\,|E(G)|)$; for $\T=\varnothing$ this is Wong's formulation. Since $G$ is connected, $\rk(M)=|V(G)|-1\ge|V(G)|/2$ whenever $|V(G)|\ge2$.
\end{proof}

We now move on to cographic pieces.
Notice that \cite[Proposition~6]{AprileFiorini2022} gives a good extended formulation of $P(M^*(G))$ of size $O(|V(G)|\,|E(G)|)$, but the difficulty is that $|V(G)|$ may be much larger than $\rk(M)=|E(G)|-|V(G)|+1$. This only happens if $G$ has few edges, i.e. many vertices of degree 2: we will take care of this case by contracting one edge for each such vertex (actually, we only contract edges that do not belong to any marked triangle, but this is enough for our purpose). Each contraction reduces $|V(G)|$ but not the rank, hence we eventually reach a matroid for which the good extended formulation from \cite{AprileFiorini2022} has the desired size. Then, it is possible to add back the contracted edges without adding too many inequalities. This is achieved by the following simple lemma on parallel elements in a matroid: indeed, the two edges incident to a degree 2 vertex of $G$ form a pair of parallel elements of $M^*(G)$.

\begin{lemma}[Parallel elements]\label{lem:parallel}
Let $M$ be a matroid, let $\T$ be a family of pairwise disjoint triangles of $M$, and let $e,f$ be parallel elements of $M$ with $f\notin\bigcup\T$. If $M\setminus f$ has a $\T$-good formulation of size $L$, then $M$ has a $\T$-good formulation of size at most $L+3$.
\end{lemma}

\begin{proof}
We use the following standard fact. For $w\in\R^{E(M)}$, let $\bar w\in\R^{E(M)-f}$ be defined by $\bar w_e:=w_e+w_f$ and $\bar w_g:=w_g$ for $g\neq e,f$. Then $w\in P(M)$ if and only if $w_e,w_f\ge0$ and $\bar w\in P(M\setminus f)$. Indeed, every flat of $M$ contains both $e$ and $f$ or neither, so the rank inequalities of $P(M)$ for $w$ are exactly those of $P(M\setminus f)$ for $\bar w$.

Let $R'$ be the projection of the given good formulation
of $M\setminus f$. For a vector $x$ in the space of
$Q_\T(M)$, let $\bar x$ be obtained by adding $x_f$ to
every copy of $e$ (recall that there are two copies of $e$ if $e\in \bigcup \T$) and deleting coordinate $f$. Define
\[
R:=\{x:\ \bar x\in R',\ x_f\ge0,\
                  x\ge0\text{ on every copy of }e\}.
\]
Since $e$ has at most two copies, this gives an extended
formulation of size at most $L+3$.

To show that $R\subseteq Q_\T(M)$, fix $x\in R$ and
an arbitrary choice. Since aggregation commutes with
taking a choice, we have
\[
\overline{x^*}=(\bar x)^*\in P(M\setminus f).
\]
Together with the nonnegativity conditions in the
definition of $R$, this implies $x^*\in P(M)$.

Conversely, let $x$ be admissible for $(M,\T)$.
For every choice, the independent set corresponding
to $x^*$ contains at most one of $e,f$, and replacing
$f$ by $e$ whenever $f$ is present preserves independence.
Thus $\bar x$ is a $0/1$ vector and every choice turns
it into the incidence vector of an independent set
of $M\setminus f$.

It remains to check the condition on marked triangles.
The only case to consider is when $x_f=1$ and $e$ belongs
to a marked triangle $T$. In this case, both copies of $e$
in $x$ are zero. Since the exceptional pair
$(\{a_T,b_T\},\{b_T,c_T\})$ covers $T$, this pair is excluded and the two copies
of $T$ must be equal. Adding $x_f$ to both copies of $e$
preserves their equality.

Hence $\bar x$ is admissible for $(M\setminus f,\T)$,
so $\bar x\in R'$ and $x\in R$.
By convexity, $P_\T(M)\subseteq R$.
\end{proof}

\begin{lemma}[Cographic pieces]\label{lem:cographic}
There is a constant $c_c$ such that the following holds. Let $G$ be a $2$-connected graph, $M:=M^*(G)$, let $V^*$ be a stable set of vertices of degree $3$ of $G$, and let $\T:=\{\delta(v):v\in V^*\}$. Then $M$ has a $\T$-good formulation of size at most $c_c\rk(M)|E(M)|$.
\end{lemma}

\begin{proof}
Put $r:=\rk(M)$ and $n:=|E(M)|$, and call the edges in
$\bigcup\T$ marked. Since $G$ is $2$-connected, each
$\delta(v)$ with $v\in V^*$ is a minimal cut. Thus these sets
are triangles of $M$, and they are pairwise disjoint because
$V^*$ is stable.

Repeat the following operation as long as the current graph has at least three vertices and there is a degree-two vertex $u$ incident with an unmarked edge
$f$ (let $e$ be its other incident edge): contract $f$.  Notice that the two neighbours
of $u$ are distinct\footnote{Here and in Lemma~\ref{lem:graphic}, graphs may have parallel edges. The formulations of \cite{Wong1980} and \cite[Propositions~5 and~6]{AprileFiorini2022} are stated in terms of the bidirected graph, and apply verbatim in this setting.}: otherwise its only neighbour would be a
cut vertex, a contradiction with the graph being 2-connected. Hence the resulting graph remains
 $2$-connected whenever it has at least three vertices.
Also, since $f$ is not marked, neither endpoint of $f$ lies in $V^*$. Hence this operation preserves the stable set $V^*$
and the corresponding marked edges. Moreover, $\{e,f\}=\delta(u)$
is a minimal cut before contraction, so $e$ and $f$ are parallel
in the current cographic matroid. Since
$M^*(G/f)=M^*(G)\setminus f$, the operation deletes an unmarked
parallel element. It preserves rank, as both the number of
edges and the number of vertices decrease by one.

Let $F$ be the set of edges of $G$ contracted this way, and let $G'$ be the graph obtained when no further such operation
is possible. Let
\[
  M':=M^*(G')=M\setminus F,\qquad
  v':=|V(G')|,\qquad m':=|E(G')|.
\]
The graph $G'$ is connected and has minimum degree at least two,
and $r=m'-v'+1$. We claim that $v'\le5r$ and $m'\le6r$.
If $v'=2$, then $m'\ge2$ and $r=m'-1\ge1$, so these bounds
follow immediately.


Suppose now that $v'\ge3$. Then
\[
  \sum_{v\in V(G')}(\deg(v)-2)=2(m'-v')=2(r-1).
\]
Consequently at most $2(r-1)$ vertices have degree at least
three, and in particular $|V^*|\le2(r-1)$. Every remaining
vertex has degree two and has both incident edges marked; otherwise
another contraction would be possible. Each such edge has its
other endpoint in $V^*$. Since vertices of $V^*$ have degree 3, there are at most $3|V^*|/2$ vertices of
degree two. Hence
\[
  v'\le  2(r-1)+ \frac32|V^*| \leq 5(r-1)\le5r,
  \qquad m'=v'+r-1\le6r.
\]

Now, if $V^*\ne\varnothing$,  Proposition~6 of
\cite{AprileFiorini2022} gives a $\T$-good formulation of $M'$
of size $O(v'm')=O(r^2)$. This proposition requires only that
$G'$ be connected, so it also applies when $v'=2$. One can check that its proof applies verbatim if $V^*=\varnothing$, with an arbitrary root: equivalently, an extended formulation of $P(M')$ of size $O(v'm'+m')=O(r^2)$ can be obtained via Wong's formulation, using the duality relationship for matroid base polytopes: $B(M^*(G'))=\mathbf1-B(M(G'))$.

Finally, restore the deleted elements in reverse order.
Thanks to Lemma~\ref{lem:parallel} each restored element
adds at most three inequalities to the formulation. We obtain a $\T$-good
formulation of $M$ of size
\[
  O(r^2)+3|F|=O(r^2+n)=O(rn),
\]
where the last equality uses $1\le r\le n$.
\end{proof}

\subsection*{Proof of Theorem~\ref{thm:main}}

We are now ready to put everything together and prove Theorem \ref{thm:main}. 

\begin{proof}[Proof of Theorem \ref{thm:main}]

Let $c:=\max\{c_g,c_c\}$, and let $C:=\max\{21c,\xc(P(R_{10}))\}$. We prove by induction on $n:=|E(M)|$ that $\xc(P(M))\le C\,r\,n$ for every regular matroid $M$ of rank $r$. If $r=0$, then $P(M)$ is a point and there is nothing to prove.


We first deal with the case where $M$ is not connected, i.e. $M=M_1\oplus_1M_2$ for some regular matroids $M_1$, $M_2$. Let $r_i:=\rk(M_i)$ and $n_i:=|E(M_i)|$: we have $r_1+r_2=r$, and $n=n_1+n_2$. It is not hard to see that, since $P(M)$ is the Cartesian product of $P(M_1)$, $P(M_2)$, $\xc(P(M))\le\xc(P(M_1))+\xc(P(M_2))$ holds, hence by induction 
\[\xc(P(M))\le C(r_1n_1+r_2n_2)\leq Crn.\]

Given the choice of $C$, the conclusion also follows if $M$ is graphic (thanks to Lemma \ref{lem:graphic} applied to $M=M(G)$, where $G$ is connected since $M$ is), cographic (thanks to Lemma \ref{lem:cographic} applied to $M=M^*(G)$, where $G$ is 2-connected since $M$ is connected), or isomorphic to $R_{10}$.

Now, suppose $M$ is a 2-sum: $M=M_1\oplus_2M_2$, with $r_i:=\rk(M_i)$ and $n_i:=|E(M_i)|$ satisfying $r=r_1+r_2-1$, $n=n_1+n_2-2$ and $n_i\ge3$, see \cite{oxley2006matroid}. Then one can conclude  $\xc(P(M))\le\xc(P(M_1))+\xc(P(M_2))$ (see \cite{AprileFiorini2022}) and, by induction, $\xc(P(M))\le C(r_1n_1+r_2n_2)$. Moreover we can assume that $r\ge3$, as every binary matroid of rank at most $2$ is graphic (apart from parallel elements, it is a restriction of $M(K_3)$). 
 Then
\[
rn-r_1n_1-r_2n_2=(r_1-1)(n_2-2)+(r_2-1)(n_1-2)-2\ge0,
\]
as, if $r_1,r_2\ge2$, both products are at least $1$; if, say, $r_1=1$, then $r_2=r\ge3$ and the second product is at least $2$. Hence $\xc(P(M))\le Crn$.

    Now, let $M$ be $3$-connected. Since $M$ is not graphic, cographic, $R_{10}$, Theorem~\ref{thm:seymour} applied to $M$ gives a tree $\tree$ satisfying conditions~(a) and~(b) of Definition~\ref{def:dectree}, and such that every node is graphic or cographic. Root $\tree$ at any node and let $\mathcal C(p)$ as in Lemma~\ref{lem:treecomp} for every node $p$. Lemmas~\ref{lem:graphic} and~\ref{lem:cographic} give a $\mathcal C(p)$-good formulation of each $M_p$ of size at most $L_p:=c\rk(M_p)|E(M_p)|$.
     By Lemma~\ref{lem:treecomp},
\[
\xc(P(M))\le3\sum_p L_p=3c\sum_p\rk(M_p)|E(M_p)|.
\]
Finally, for any 3-sum $N=N_1\oplus_3 N_2$ we have $\rk(N)=\rk(N_1)+\rk(N_2)-2\geq \rk(N_i)$, $i=1,2$, since $\rk(N_{3-i})\geq 2$ as both pieces contain a triangle. Hence, applying this along the sequence of $3$-sums, we have $\rk(M_p)\leq r$ for each $p$.
Applying 
the definition of 3-sum repeatedly, we have 
$n-6=\sum_p\bigl(|E(M_p)|-6\bigr)$.
 Every $M_p$ has at least $7$ elements by Definition \ref{def:dectree}, so $|E(M_p)|\le 7(|E(M_p)|-6)$. Summing gives $\sum_p|E(M_p)|\le7(n-6)\le7n$. Therefore
\[
\xc(P(M))\le3\,c\, r\sum_p|E(M_p)|\le21c \,r\, n\leq C\, r\, n.
\]
\end{proof}

\section*{Acknowledgements and AI statement}

The proofs in this paper are the result of many interactions with various versions of Claude and ChatGPT, which most notably found the gadget. A more involved proof of Theorem \ref{thm:main} was also found by Christoph Hertrich and Stefan Kober using ChatGPT. The author thanks both of them for helpful discussions.

\bibliographystyle{plain}   
\bibliography{references}
\end{document}